\documentclass[12pt,twoside,leqno,letterpaper]{article}

\usepackage{amsmath,amsthm}
\usepackage{amssymb}
\usepackage{enumitem}
\usepackage{microtype}
\usepackage{stmaryrd}
\usepackage[hidelinks,implicit=false]{hyperref}
\newcommand{\ManuscriptTitle}{Miyashita's Criteria for Separable,\texorpdfstring{\\}{ }%
Hirata Separable, and Frobenius Polynomials:\texorpdfstring{\\}{ }%
A Unified Proof via\texorpdfstring{\\}{ }%
Twisted Frobenius Extensions}
\hypersetup{pdftitle={\ManuscriptTitle},pdfauthor={Satoshi Yamanaka}}

\numberwithin{equation}{section}

\DeclareMathOperator{\Hom}{Hom}

\newtheorem{Theorem}{Theorem}[section]
\newtheorem{Corollary}[Theorem]{Corollary}
\newtheorem{Proposition}[Theorem]{Proposition}
\newtheorem{Lemma}[Theorem]{Lemma}

\theoremstyle{definition}
\newtheorem{Definition}[Theorem]{Definition}
\newtheorem{Remark}[Theorem]{Remark}
\newtheorem{Example}[Theorem]{Example}

\setlist[enumerate,1]{label=\upshape(\arabic*),ref=\arabic*,leftmargin=*}

\begin{document}

\title{\ManuscriptTitle}
\author{Satoshi Yamanaka\\
Advanced Science Course\\
Department of Integrated Science and Technology\\
National Institute of Technology, Tsuyama College\\
708-8509 Tsuyama, Okayama, Japan\\
E-mail: \href{mailto:yamanaka@tsuyama.kosen-ac.jp}{yamanaka@tsuyama.kosen-ac.jp}}

\date{}
\maketitle

\renewcommand{\thefootnote}{}
\footnote{2020 \emph{Mathematics Subject Classification}: Primary 16S36; Secondary 16H05.}
\footnote{\emph{Key words and phrases}: Skew polynomial rings, separable extensions,
Hirata separable extensions, twisted Frobenius extensions.}
\renewcommand{\thefootnote}{\arabic{footnote}}
\setcounter{footnote}{0}

\begin{abstract}
Let $R=B[X;\rho,D]$ be the skew polynomial ring over
a ring $B$ with an automorphism $\rho$ and a $\rho$-derivation $D$,
and let $f\in R$ be monic of degree $m\geq 1$ with $fR=Rf$.
Miyashita characterized when $R/fR$ is a separable, Hirata separable,
or Frobenius extension of $B$.
We give unified and direct alternative proofs of these three known
criteria; no new criteria are claimed.
We observe that Miyashita's dual-basis formulas yield an explicit
$\rho^{m-1}$-Frobenius coordinate system for $R/fR$ over $B$, so that
each criterion becomes a specialization of a general statement on
twisted Frobenius extensions.
This explains why the same twisted centralizer occurs in all three
criteria.
Unlike earlier elementary proofs of the first two criteria, the present
proofs cover Miyashita's setting in full generality.
\end{abstract}

\section{Introduction}
\label{sec:introduction}

Let $B$ be a ring, let $R=B[X;\rho,D]$ be a skew polynomial ring
over $B$, and let $f\in R$ be a monic polynomial of positive degree
with $fR=Rf$; the precise setting is recalled below.
Miyashita \cite{Miyashita1979SkewPolynomialRing} characterized when the
quotient ring $R/fR$ is a separable, a Hirata separable, or a Frobenius
extension of $B$ (Theorems~\ref{thm:separable}--\ref{thm:Frobenius}
below).
The purpose of this paper is not to obtain new theorems but to give
unified and direct alternative proofs of these three known criteria.
By \emph{unified} we mean that all three criteria are derived from a
single explicit $\rho^{m-1}$-Frobenius coordinate system for $R/fR$
over $B$, where $m=\deg(f)$, by specializing general statements on
twisted Frobenius extensions.
By \emph{direct} we mean that, apart from standard facts on Frobenius
and Hirata separable extensions that we cite, every step is proved in
full; in particular, the argument does not rely on the framework of
$(*)$-positively filtered rings, and the step quoted as well known in
Miyashita's proof of the Frobenius criterion is proved here.

The twisted Frobenius viewpoint also explains the shape of Miyashita's
criteria. All three are stated in terms of the same twisted centralizer
of $B$ in $R/fR$. For a twisted Frobenius extension, the corresponding
twisted centralizer parametrizes the central elements of the tensor
square, which govern separability and Hirata separability, and it
contains a unit if and only if the extension is Frobenius.
A detailed comparison with Miyashita's proofs follows the statements
of his theorems.

Throughout this paper, $S/T$ denotes a ring extension
in which $T$ is a subring of $S$ and both rings have
the same identity element 1. 
For a ring $U$, a ring automorphism $\tau : U \to U$,
and a $U$-$U$-bimodule $M$, set
\[
Z_U^\tau(M)=\{ \mu \in M \, | \, \tau(c)\mu=\mu c \ (\forall \, c \in U)\}.
\]
In particular, when $\tau=1_U$ (the identity map of $U$),
we put
\[
Z_U(M)=Z_U^{1_U}(M)=\{ \mu \in M \, | \, c\mu=\mu c \ (\forall \, c \in U)\}.
\]
We call the elements of $Z_U(M)$ the $U$-central elements of $M$.
We denote by $U^\times$ the group of units of a ring $U$.
We recall three properties of ring extensions.
A ring extension $S/T$ is called \emph{separable} if 
there exists $\sum_i s_i \otimes s_i' \in Z_S(S \otimes_T S)$
($s_i , s_i' \in S$)
such that $\sum_i s_i s_i' =1$ (see \cite[Definition~2]{HirataSugano1966Semisimple}).
We call $S/T$ \emph{Hirata separable} (or \emph{H-separable}) 
if, as an $S$-$S$-bimodule, $S \otimes_T S$ is isomorphic to a direct
summand of a finite direct sum of copies of $S$
(see \cite{Hirata1968SomeTypes} and
\cite[p.~265]{Sugano1967SemisimpleSeparable}).
By \cite[Proposition~1]{Sugano1970SeparableFrobenius}, $S/T$ is
Hirata separable if and only if $1 \otimes 1 \in Z_T(S) Z_S(S\otimes_TS)$.
Here the membership condition means that there exist finitely many elements
$v_j \in Z_T(S)$ and $\mu_j \in Z_S(S\otimes_T S)$
such that $1 \otimes 1 = \sum_{j}v_j \mu_j$.
Let $\beta: T \to T$ be a ring automorphism.
We call $S/T$ a (left) \emph{$\beta$-Frobenius extension}
(or a \emph{Frobenius extension of the second kind})
if $S$ is a finitely generated projective right $T$-module and
$S \cong {}_\beta \Hom_T(S_T,T_T)$ as $T$-$S$-bimodules,
where ${}_\beta \Hom_T(S_T,T_T)$ denotes the $T$-$S$-bimodule
$\Hom_T(S_T,T_T)$ whose left $T$-action is twisted by $\beta$, 
that is,
$(t \cdot \phi \cdot s)(s')=\beta(t)\phi(ss')$
for all $t \in T$, $s,s' \in S$, and $\phi \in \Hom_T(S_T,T_T)$
(see \cite[Definition~1.1]{FischmanMontgomerySchneider1997FrobeniusExtensions};
such extensions go back to Nakayama and Tsuzuku
\cite{NakayamaTsuzuku1960FrobeniusExtensionsI}, whose convention is
compared with ours in Section~\ref{sec:beta-frobenius-extensions}).
It follows from
\cite[Proposition~1.3]{FischmanMontgomerySchneider1997FrobeniusExtensions}
that $S/T$ is $\beta$-Frobenius if and only if there exist
an additive map $E:S \to T$ satisfying
\[
E(t_1 s t_2)=\beta(t_1)E(s)t_2 \quad 
(\forall \, t_1,t_2 \in T, \, s \in S)
\]
and 
finitely many elements $z_i,w_i \in S$ such that 
\[
s=\sum_iz_iE(w_is)=\sum_i \beta^{-1}(E(sz_i)) w_i 
\quad (\forall s \in S). 
\]
We call $(E,z_i,w_i)$ a \emph{$\beta$-Frobenius coordinate system}. 
When $\beta=1_T$, a $1_T$-Frobenius extension is simply called a
\emph{Frobenius extension}
(or a \emph{Frobenius extension of the first kind}),
and a $1_T$-Frobenius coordinate system is simply called a
\emph{Frobenius coordinate system}.

Let $B$ be a ring with identity element $1$, and let $\rho$ be an
automorphism of $B$.
Let $D:B\to B$ be a $\rho$-derivation, that is, an additive map satisfying
\[
D(b_1b_2)=D(b_1)\rho(b_2)+b_1D(b_2)
\quad (\forall \, b_1,b_2\in B).
\]
Let $R=B[X;\rho,D]$ be the skew polynomial ring with multiplication
determined by $bX=X\rho(b)+D(b)$ for all $b\in B$.
For $g=\sum_{i=0}^n X^i b_i \in R$ ($b_i \in B$) with $b_n \neq 0$,
we say that $g$ has degree $n$ and write $\deg (g)=n$.
If, moreover, $b_n=1$, we say that $g$ is \emph{monic}; by
\eqref{eq:bX^n-X^nb} below, this does not depend on whether right or
left coefficients are used.
We also set $\deg(0)=-\infty$.
Write $R_{(0)}=B[X;\rho,D]_{(0)}$ for the set of monic polynomials
$f\in R$ satisfying $fR=Rf$
(see \cite[Lemma~1.14]{Miyashita1979SkewPolynomialRing} and
\cite[Lemma~1.1]{Ikehata1980SeparableFrobenius} for
characterizations of the elements of $R_{(0)}$).
Let $f\in R_{(0)}$ have positive degree. 
As shown in Section~\ref{sec:frobenius-coordinate-system}, 
the canonical map $B\to R/fR$ is injective. 
We therefore regard $B$ as a subring of $R/fR$.
We call $f$ \emph{separable}, \emph{Hirata separable}, or \emph{Frobenius}
if the quotient ring $R/fR$ is a separable, Hirata separable, or Frobenius
extension of $B$, respectively.

From now on, we fix a positive integer $m$ and a polynomial
$f\in R_{(0)}$ of degree $m$, and we write
\[
f=\sum_{i=0}^{m}X^i b_i^f \quad (b_i^f\in B,\, b_m^f=1).
\]
For $0\leq j\leq m-1$, define
\[
Y_j=\sum_{k=j+1}^{m} X^{k-j-1} b_k^f\in R.
\]
Set $I=fR=Rf$ and $A=R/I=R/fR$. Write $x=X+I$ and $y_j=Y_j+I$
($0\leq j\leq m-1$).

We state Miyashita's three criteria in the notation above.
\begin{Theorem}[{\cite[Theorem~1.8]{Miyashita1979SkewPolynomialRing}}]
    \label{thm:separable}
The polynomial $f$ 
is separable if and only if
there exists $u \in Z_B^{\rho^{m-1}}(A)$ such that 
$\sum_{j=0}^{m-1} y_j u x^j=1$.
\end{Theorem}

\begin{Theorem}[{\cite[Theorem~1.9]{Miyashita1979SkewPolynomialRing}, as formulated in
    \cite[Theorem~1.1]{Ikehata1981Azumaya}}]
    \label{thm:H-separable}
The polynomial $f$ 
is Hirata separable
if and only if there exist finitely many elements
$v_j  \in Z_B(A)$ and $u_j \in Z_B^{\rho^{m-1}}(A)$ such that 
$\sum_j v_j x^{m-1} u_j = 1$  and 
$\sum_j v_j x^i u_j = 0 \ (0 \leq i \leq m-2)$.
\end{Theorem}

\begin{Theorem}[{\cite[Proposition~1.13]{Miyashita1979SkewPolynomialRing}}]
    \label{thm:Frobenius}
The polynomial $f$ 
is Frobenius
if and only if 
there exists $u \in Z_B^{\rho^{m-1}}(A)$ such that 
$u$ is invertible in $A$, 
that is, $A^\times \cap Z_B^{\rho^{m-1}}(A) \neq \emptyset$.
\end{Theorem}

Miyashita's proofs are formulated in the framework of $(*)$-positively
filtered rings. They rest on a non-singular bilinear map with values in
a quotient $R/M_1$ of $R$
(see Remark~\ref{rem:twisted-Frobenius-in-Miyashita}), which Miyashita
derives from \cite[Lemma~1.1]{Miyashita1979SkewPolynomialRing} and
which is treated in greater generality in
\cite[Theorem~12 and its Corollary]{Miyashita1978NonSingular};
on Hom--tensor isomorphisms
\cite[Lemmas~1.6 and~1.7]{Miyashita1979SkewPolynomialRing}; and, for
Theorem~\ref{thm:Frobenius}, on a fact about invertible bimodules that
is quoted as well known \cite[pp.~323--324]{Miyashita1979SkewPolynomialRing}.
In \cite{YamanakaIkehata2012AlternativeProof}, the author and Ikehata
gave elementary proofs of Theorems~\ref{thm:separable}
and~\ref{thm:H-separable}, based on coefficient computations, for skew
polynomial rings of automorphism type $B[X;\rho]$ and of derivation type
$B[X;D]$. The author subsequently gave such proofs of the same two
criteria in $B[X;\rho,D]$ under the additional assumptions that
$\rho D=D\rho$ and that the right coefficients of $f$ lie in
$B^\rho=\{b\in B\mid \rho(b)=b\}$ \cite{Yamanaka2017AlternativeProofII}.
Miyashita's theorems require neither assumption.

Our proofs follow the overall pattern of Miyashita's argument, but each
step becomes an instance of a general statement on $\beta$-Frobenius
extensions: the dual-basis formulas of
\cite[Proposition~1.4]{Miyashita1979SkewPolynomialRing} become the
coordinate system $(\lambda,y_i,x^i)$ of
Proposition~\ref{prop:rho^{m-1}-FCS}; Miyashita's description of
$A$-central tensors \cite[Lemma~1.7]{Miyashita1979SkewPolynomialRing}
becomes Lemma~\ref{lem:Z_S(S otimes_T S)}; and the step quoted as well known is
replaced by a theorem of Nakayama and Tsuzuku
\cite[Proposition~2]{NakayamaTsuzuku1960FrobeniusExtensionsI} (see also
\cite[Proposition~7.3]{Kadison1999FrobeniusExtensions}), which we prove
in Proposition~\ref{prop:beta-Frobenius to be beta'-Frobenius}.
This has three consequences.
First, it explains why the same twisted centralizer
$Z_B^{\rho^{m-1}}(A)$ occurs in all three criteria: it parametrizes the
$A$-central elements of $A\otimes_B A$, and $A/B$ is Frobenius if and
only if $Z_B^{\rho^{m-1}}(A)$ contains a unit of $A$.
Second, the forms of the Hirata separability condition used in
\cite[Theorem~1.9]{Miyashita1979SkewPolynomialRing},
\cite[Theorem~1.1]{Ikehata1981Azumaya}, and
\cite{Yamanaka2017AlternativeProofII,YamanakaIkehata2012AlternativeProof}
become equivalent conditions in a single statement,
Proposition~\ref{prop:beta-Frobenius to be H-separable}
(see Remark~\ref{rem:three-forms}).
Third, unlike the elementary proofs in
\cite{Yamanaka2017AlternativeProofII,YamanakaIkehata2012AlternativeProof},
the argument needs no assumption beyond $fR=Rf$ and no coefficient
computations for $A$-central tensors.

In Section~\ref{sec:frobenius-coordinate-system}, we use the right
$B$-basis $\{y_i \mid 0\leq i\leq m-1\}$,
the left $B$-basis $\{x^i \mid 0\leq i\leq m-1\}$,
and the coefficient map $\lambda$,
which extracts the right coefficient of $x^{m-1}$, and verify directly
that $(\lambda,y_i,x^i)$ is a $\rho^{m-1}$-Frobenius coordinate system
for $A/B$. This is a reformulation of Miyashita's formulas
(see Remark~\ref{rem:twisted-Frobenius-in-Miyashita}).

In Section~\ref{sec:beta-frobenius-extensions}, we collect, with proofs,
the general facts on a $\beta$-Frobenius extension $S/T$ that we need.
We describe $Z_S(S\otimes_T S)$ in terms of $Z_T^\beta(S)$ and use this
description to obtain coordinate criteria for separability, due to
Kadison \cite{Kadison1999TwistedFrobeniusBimodule}, and for Hirata
separability, based on Sugano's criterion
\cite{Sugano1970SeparableFrobenius}; for $\beta=1_T$, both criteria go
back to Miyashita \cite[Proposition~2.4]{Miyashita1970Galois}.
We also include a proof of the criterion of Nakayama and
Tsuzuku \cite[Proposition~2]{NakayamaTsuzuku1960FrobeniusExtensionsI}
(see also \cite[Proposition~7.3]{Kadison1999FrobeniusExtensions})
for a $\beta$-Frobenius extension to be $\beta'$-Frobenius,
where $\beta'$ is another automorphism of $T$,
together with the corresponding $\beta'$-Frobenius coordinate system.
Taking $\beta'=1_T$ gives a criterion
for $S/T$ to be a Frobenius extension.

In Section~\ref{sec:miyashita-alternative-proofs}, we apply these
criteria to $A/B$ with $\beta=\rho^{m-1}$ to prove Miyashita's three
characterizations, and we compare the resulting forms of the criteria
with those in the literature. Example~\ref{ex:twist-needed} shows that
the twist $\rho^{m-1}$ cannot be removed in general.

\section{A $\rho^{m-1}$-Frobenius coordinate system}
\label{sec:frobenius-coordinate-system}

In this section, we recall the bases and coefficient maps used in
\cite[Section~1]{Miyashita1979SkewPolynomialRing}.
We then verify directly that $(\lambda,y_i,x^i)$, 
where $\lambda$ is the
coefficient map defined below, 
is a $\rho^{m-1}$-Frobenius coordinate
system for $A/B$.
The identities involved are those of
\cite[Lemma~1.1(1) and Proposition~1.4]{Miyashita1979SkewPolynomialRing},
rewritten in terms of $\lambda$
(see Remark~\ref{rem:twisted-Frobenius-in-Miyashita});
we include the short proofs to keep the paper self-contained.

Recall that multiplication in the skew polynomial ring $R=B[X;\rho,D]$
is determined by
\begin{equation}
  b X = X\rho(b) + D(b) \quad (\forall \, b \in B).
  \label{eq:the left multiplication on X}
\end{equation}
Since $\rho$ is an automorphism, \eqref{eq:the left multiplication on X}
is equivalent to
\begin{equation}
  X b = \rho^{-1}(b) X-D(\rho^{-1}(b)) \quad (\forall \, b \in B).
  \label{eq:the right multiplication on X}
\end{equation}
For every $b \in B$ and $n \geq 1$, induction using
\eqref{eq:the left multiplication on X}
and \eqref{eq:the right multiplication on X} gives
\begin{equation}
  b X^n = X^n \rho^n(b)+r_{n-1}
  \quad\text{and}\quad
  X^n b = \rho^{-n}(b) X^n+r'_{n-1},
  \label{eq:bX^n-X^nb}
\end{equation}
where $r_{n-1}$ and $r'_{n-1}$ belong to $\bigoplus_{i=0}^{n-1} X^i B$
and $\sum_{i=0}^{n-1} B X^i$, respectively.
Applying these identities to each positive power up to $n$ gives
$\bigoplus_{i=0}^n X^i B=\sum_{i=0}^n B X^i$.
If $b_k\ne 0$, the coefficient of $X^k$ in the right-coefficient
expansion of $\sum_{i=0}^k b_i X^i$ is $\rho^k(b_k)\ne 0$.
Thus the sum $\sum_{i=0}^n B X^i$ is also direct.
We denote the resulting $B$-$B$-bimodule by $R_n$. Thus
\[
R_n=\bigoplus_{i=0}^{n}X^iB=\bigoplus_{i=0}^{n}BX^i.
\]
We set $R_{-1}=\{0\}$ and $R_0=B$.

Recall that $f \in R_{(0)}$ has degree $m \geq 1$.
For every $g \in R$, there exist unique $q \in R$ and
$r_{m-1} \in R_{m-1}$ such that
\begin{equation}
  g=fq+r_{m-1}.
  \label{eq:q=fq+r}
\end{equation}
Indeed, if $h\neq 0$ has leading term $X^k c$ with $c\neq 0$ in its
right-coefficient expansion, then the monicity of $f$ and
\eqref{eq:bX^n-X^nb} give $X^{m+k}c$ as the leading term of $fh$;
in particular, $\deg(fh)=m+\deg(h)$.
If $\deg(g)<m$, take $q=0$ and $r_{m-1}=g$.
If $\deg(g)=n\geq m$ and $g=X^n b+r_{n-1}$ with $b\ne 0$
and $r_{n-1}\in R_{n-1}$, then $g-fX^{n-m}b\in R_{n-1}$.
Each such step lowers the degree, so repeating it yields
$q$ and $r_{m-1}$ satisfying \eqref{eq:q=fq+r}.
To prove uniqueness, suppose that $fq+r_{m-1}=fq'+r'_{m-1}$
with $r_{m-1},r'_{m-1}\in R_{m-1}$.
If $q\ne q'$, then
\[
\deg(f(q-q'))=m+\deg(q-q')\geq m,
\]
contradicting $f(q-q')=r'_{m-1}-r_{m-1}\in R_{m-1}$.
Thus $q=q'$ and $r_{m-1}=r'_{m-1}$.

Therefore, \(R=R_{m-1}\oplus fR=R_{m-1}\oplus I\) as $B$-$B$-bimodules.
The canonical projection $\pi\colon R\to A$, given by $\pi(g)=g+I$,
restricts to an isomorphism of $B$-$B$-bimodules from $R_{m-1}$ to $A$.
Since $B\subseteq R_{m-1}$, we have $B\cap I=\{0\}$, and $\pi$ identifies
$B$ with a subring of $A$.
Since $\pi(X^i)=x^i$, the right and left module decompositions of $R_{m-1}$ give
\[
  A=\bigoplus_{i=0}^{m-1}x^i B=\bigoplus_{i=0}^{m-1}B x^i.
\]
Consequently, $\{x^i\mid 0\leq i\leq m-1\}$ is a basis of $A$
both as a right $B$-module and as a left $B$-module.

The following lemma is obtained by iterating the decompositions
for monic polynomials in
\cite[p.~319]{Miyashita1979SkewPolynomialRing}
and using the isomorphism $R_{m-1}\cong A$ established above.
We include a direct proof.

\begin{Lemma}\label{lem:basis of A generated by monic polynomials}
For each $i$ with $0\leq i \leq m-1$, let $g_i$ be a monic polynomial of degree $i$, and set $\hat{g}_i=g_i +I$.
Then
$A=\bigoplus_{i=0}^{m-1}\hat{g}_i B=\bigoplus_{i=0}^{m-1}B\hat{g}_i$, 
that is, $\{\hat{g}_i \mid 0 \leq i \leq m-1\}$
is a basis of $A$ both as a right $B$-module and as a left $B$-module.
\end{Lemma}

\begin{proof}
Fix $i$ with $0\leq i\leq m-1$, and let $b\in B$.
If $i\geq 1$, then $g_i-X^i\in R_{i-1}$ by monicity, and
\eqref{eq:bX^n-X^nb} gives
\[
  g_i b \equiv X^i b \quad \text{and} \quad
  \rho^{-i}(b)g_i \equiv X^i b \pmod{R_{i-1}}.
\]
The same congruences hold for $i=0$ because $g_0=1$ and $R_{-1}=\{0\}$.
For any $p_i=X^i c+r_{i-1}\in R_i$ with $c\in B$ and
$r_{i-1}\in R_{i-1}$, these congruences give
\[
  p_i-g_i c\in R_{i-1} \quad \text{and} \quad
  p_i-\rho^{-i}(c)g_i\in R_{i-1}.
\]
Hence
\[
  R_i=R_{i-1}+g_i B=R_{i-1}+B g_i.
\]
For $b\ne 0$, the leading coefficients of $g_i b$ and $b g_i$ in their
right-coefficient expansions are $b$ and $\rho^i(b)$, respectively.
Since $\rho$ is an automorphism, both polynomials have degree $i$.
Thus the maps $b\mapsto g_i b$ and $b\mapsto b g_i$ are injective, and
$R_{i-1}\cap g_i B=R_{i-1}\cap B g_i=\{0\}$. It follows that
\[
  R_i=R_{i-1}\oplus g_i B=R_{i-1}\oplus B g_i,
\]
where the first direct sum is taken in right $B$-modules and the second in
left $B$-modules. Iterating these decompositions gives
\begin{equation}
  R_{m-1}=\bigoplus_{i=0}^{m-1}g_i B=\bigoplus_{i=0}^{m-1}B g_i.
  \label{eq:R_{m-1}=bigoplus_{i=0}^{m-1}B g_i=bigoplus_{i=0}^{m-1}g_iB}
\end{equation}
By injectivity of the maps above, $\{g_i\mid 0\leq i\leq m-1\}$ is a basis
of $R_{m-1}$ both as a right $B$-module and as a left $B$-module.
The $B$-$B$-bimodule isomorphism $\pi|_{R_{m-1}}\colon R_{m-1}\to A$
sends $g_i$ to $\hat{g}_i$. Applying it to
\eqref{eq:R_{m-1}=bigoplus_{i=0}^{m-1}B g_i=bigoplus_{i=0}^{m-1}g_iB} gives
\[
  A=\bigoplus_{i=0}^{m-1}\hat{g}_i B=\bigoplus_{i=0}^{m-1}B\hat{g}_i.
\]
\end{proof}

Recall that $y_i=Y_i+I\in A$ ($0\leq i\leq m-1$).
The right $B$-basis $\{y_i \mid 0 \leq i \leq m-1\}$ of $A$
is also used in
\cite[p.~320]{Miyashita1979SkewPolynomialRing}.
Since $Y_{m-1-i}$ is a monic polynomial of degree $i$ for each
$i$ with $0\leq i\leq m-1$,
Lemma~\ref{lem:basis of A generated by monic polynomials}
yields the following corollary.

\begin{Corollary}\label{cor:y_i is a basis of A}
We have $A= \bigoplus_{i=0}^{m-1} y_i B
= \bigoplus_{i=0}^{m-1} B y_i$. 
In particular, $\{y_i \mid 0\leq i \leq m-1\}$ is a basis of $A$
both as a right $B$-module and as a left $B$-module.
\end{Corollary}

\begin{Definition}
Let $\lambda\colon A\to B$ be the \emph{coefficient map} that extracts the coefficient of
$x^{m-1}$ in the expansion with respect to the right $B$-basis
$\{x^i\mid 0\leq i\leq m-1\}$. Explicitly,
\[
\lambda\left(\sum_{i=0}^{m-1}x^i b_i\right)=b_{m-1}
\quad (b_i\in B).
\]
\end{Definition}

The right $B$-basis above makes $\lambda$ well defined and right $B$-linear.
Set $M_1=R_{m-2}\oplus I$.
Since $R=R_{m-2}\oplus X^{m-1}B\oplus I=R_{m-2}\oplus BX^{m-1}\oplus I$,
there are a right $B$-module isomorphism $\kappa\colon R/M_1\to B$ and a
left $B$-module isomorphism $\kappa^*\colon R/M_1\to B$ such that
\[
\kappa(X^{m-1}b+M_1)=b
\quad\text{and}\quad
\kappa^*(bX^{m-1}+M_1)=b
\quad (b\in B).
\]
These are the maps denoted by $\pi$ and $\pi^*$ in
\cite[p.~321]{Miyashita1979SkewPolynomialRing}; we write $\kappa$ and
$\kappa^*$ because $\pi$ denotes the canonical projection $R\to A$ here.
Then $\lambda$ is the composite of the natural
quotient map of $B$-$B$-bimodules $A\to R/M_1$, given by $g+I\mapsto g+M_1$,
and $\kappa$; that is, $\lambda(g+I)=\kappa(g+M_1)$ for $g\in R$.
We use $\lambda$ throughout the rest of this paper.

Part~\eqref{item:lambda-properties-1} of the following lemma reformulates Miyashita's congruence
\cite[Lemma~1.1(1)]{Miyashita1979SkewPolynomialRing} in terms of $\lambda$.
Part~\eqref{item:lambda-properties-2} describes the twisted left $B$-linearity of $\lambda$;
for $a=x^{m-1}$, it is the identity $\kappa(bX^{m-1}+M_1)=\rho^{m-1}(b)$
noted in \cite[p.~321]{Miyashita1979SkewPolynomialRing}.
We give direct proofs of both statements.

\begin{Lemma}\label{lem:lambda-properties}
The map $\lambda:A\to B$ satisfies the following identities.
\begin{enumerate}
\item\label{item:lambda-properties-1}
$\lambda(x^iy_j)=\delta_{ij}$ for $0\leq i,j\leq m-1$, where $\delta_{ij}$
is the Kronecker delta.

\item\label{item:lambda-properties-2}
$\lambda(ba)=\rho^{m-1}(b)\lambda(a)$
for every $b \in B$ and $a \in A$.
\end{enumerate}
\end{Lemma}

\begin{proof}
\begin{enumerate}
\item First, $\deg(X^iY_j)=m-j-1+i$.
If $i<j$, then $\deg(X^iY_j)\leq m-2$, so $\lambda(x^iy_j)=0$.
If $i=j$, then $X^iY_j$ is a monic polynomial of degree $m-1$, so
$\lambda(x^iy_j)=1$.
If $i>j$, the definitions of $Y_j$ and $f$ give
\begin{align*}
X^iY_j &=X^{i}\sum_{k=j+1}^{m} X^{k-j-1} b_{k}^f\\
&=X^{i-j-1}\sum_{k=j+1}^{m} X^{k} b_{k}^f\\
&=X^{i-j-1}\left(f-\sum_{k=0}^{j} X^k b_k^f\right)\\
&=X^{i-j-1}f-\sum_{k=0}^{j} X^{i-j-1+k} b_k^f.
\end{align*}
Since $X^{i-j-1}f\in I$, we have
\[
  x^iy_j=-\sum_{k=0}^{j} x^{i-j-1+k} b_k^f.
\]
Every exponent on the right-hand side is at most $i-1\leq m-2$, so
$\lambda(x^iy_j)=0$.

\item Let $b\in B$ and write $a=\sum_{i=0}^{m-1}x^i b_i
=\sum_{i=0}^{m-1}X^i b_i+I$ with $b_i\in B$.
If $m=1$, then $a=b_0+I$ and $\lambda(ba)=bb_0=\rho^0(b)\lambda(a)$.
Now assume $m\geq 2$. The terms $bX^i b_i$ with $i<m-1$ lie in $R_{m-2}$.
Applying \eqref{eq:bX^n-X^nb} to the remaining term gives
\[
  b\sum_{i=0}^{m-1}X^i b_i=X^{m-1}\rho^{m-1}(b)b_{m-1}+r_{m-2}
\]
for some $r_{m-2}\in R_{m-2}$. Hence
\begin{align*}
	\lambda(ba)
	&=\lambda\left(b\sum_{i=0}^{m-1}X^ib_i+I \right)\\
	&=\lambda \left(X^{m-1}\rho^{m-1}(b)b_{m-1} +r_{m-2} +I \right)\\
	&=\rho^{m-1}(b)b_{m-1}\\
	&=\rho^{m-1}(b)\lambda(a).
\end{align*}

\end{enumerate}
\end{proof}

Lemma~\ref{lem:lambda-properties} yields the following proposition.

\begin{Proposition}\label{prop:rho^{m-1}-FCS}
The ring extension $A/B$ is a $\rho^{m-1}$-Frobenius extension, 
and
$(\lambda,y_i,x^i)$ is a $\rho^{m-1}$-Frobenius coordinate system 
for $A/B$.
\end{Proposition}

\begin{proof}
By 
\cite[Proposition~1.3]{FischmanMontgomerySchneider1997FrobeniusExtensions},
it suffices to show that
 $(\lambda,y_i,x^i)$ is a $\rho^{m-1}$-Frobenius coordinate system 
for $A/B$. 
By the right $B$-linearity of $\lambda$ and
Lemma~\ref{lem:lambda-properties}\eqref{item:lambda-properties-2}, we have
\[
\lambda(b_1 a b_2)=\rho^{m-1}(b_1)\lambda(a)b_2 \quad 
(\forall \, b_1,b_2 \in B, \ a \in A).
\]
Let $a$ be an arbitrary element of $A$.
By Corollary~\ref{cor:y_i is a basis of A},
we can write $a=\sum_{i=0}^{m-1} y_i b_i$ ($b_i \in B$). 
By the right $B$-linearity of $\lambda$ and
Lemma~\ref{lem:lambda-properties}\eqref{item:lambda-properties-1}, we have
\begin{align*}
\lambda(x^i a) = \sum_{j=0}^{m-1}\lambda(x^i y_j b_j) 
= \sum_{j=0}^{m-1} \lambda(x^i y_j) b_j = b_i 
\quad (0 \leq i \leq m-1).
\end{align*}
Thus 
\begin{align*}
a=\sum_{i=0}^{m-1} y_i b_i=\sum_{i=0}^{m-1} y_i \lambda(x^i a).
\end{align*}
Next, since $\{x^i \mid 0 \leq i \leq m-1\}$ is a basis of $A$
as a left $B$-module, 
we can write $a=\sum_{i=0}^{m-1} c_i x^i$ ($c_i \in B$). 
By parts~\eqref{item:lambda-properties-1} and 
\eqref{item:lambda-properties-2} of Lemma~\ref{lem:lambda-properties}, 
we obtain
\begin{align*}
\lambda(a y_i) &= \sum_{j=0}^{m-1}\lambda(c_j x^j y_i)\\
&= \sum_{j=0}^{m-1} \rho^{m-1}(c_j) \lambda(x^j y_i) \\
&= \rho^{m-1}(c_i)
\quad (0 \leq i \leq m-1).
\end{align*}
This means that $c_i = \rho^{1-m}(\lambda(a y_i))$ 
for $0 \leq i \leq m-1$, and hence 
\begin{align*}
a=\sum_{i=0}^{m-1} c_i x^i
= \sum_{i=0}^{m-1} \rho^{1-m}(\lambda(a y_i)) x^i.
\end{align*}
Therefore, $(\lambda,y_i,x^i)$ is a $\rho^{m-1}$-Frobenius
coordinate system for $A/B$.
\end{proof}

\begin{Remark}\label{rem:twisted-Frobenius-in-Miyashita}
For every monic polynomial $g\in R$ of positive degree with $gR=Rg$,
Proposition~\ref{prop:rho^{m-1}-FCS} shows that $R/gR$ is a
$\rho^{\deg(g)-1}$-Frobenius extension of $B$.
The identities behind this statement are Miyashita's.
Since $I=fR=Rf$, Miyashita's polynomial $f^*$ coincides with $f$
\cite[p.~321]{Miyashita1979SkewPolynomialRing}, and his dual-basis
formulas \cite[Proposition~1.4]{Miyashita1979SkewPolynomialRing} read
\[
p+I=\sum_{i=0}^{m-1}\kappa^*(pY_i+M_1)x^i
\quad\text{and}\quad
p+I=\sum_{i=0}^{m-1}y_i\,\kappa(X^ip+M_1)
\quad (p\in R).
\]
Since $\lambda(p+I)=\kappa(p+M_1)$ and
$\kappa^*=\rho^{1-m}\circ\kappa$ \cite[p.~321]{Miyashita1979SkewPolynomialRing},
these are exactly the two expansions obtained in the proof of
Proposition~\ref{prop:rho^{m-1}-FCS}.
What Proposition~\ref{prop:rho^{m-1}-FCS} adds is the observation that,
together with
Lemma~\ref{lem:lambda-properties}\eqref{item:lambda-properties-2},
these formulas form a $\rho^{m-1}$-Frobenius coordinate system in the
sense of \cite{FischmanMontgomerySchneider1997FrobeniusExtensions}, so
that the general results of Section~\ref{sec:beta-frobenius-extensions}
apply to $A/B$.
Miyashita also observed, as a consequence of
\cite[Lemma~1.1]{Miyashita1979SkewPolynomialRing}, that the map
$(p+I,q+I)\mapsto pq+M_1$ $(p,q\in R)$ induces an isomorphism
${}_BA_A\cong{}_B\Hom_B(A_B,(R/M_1)_B)_A$
\cite[pp.~320--321 and p.~323]{Miyashita1979SkewPolynomialRing};
a proof in a more general setting is given in
\cite[Theorem~12 and its Corollary]{Miyashita1978NonSingular}.
Composing the values of this isomorphism with $\kappa$, we obtain the
$B$-$A$-bimodule isomorphism
$A\to{}_{\rho^{m-1}}\Hom_B(A_B,B_B)$, $a\mapsto[a'\mapsto\lambda(aa')]$,
which is the isomorphism~\eqref{isomorphism from FMS} of
Section~\ref{sec:beta-frobenius-extensions} for the coordinate system
$(\lambda,y_i,x^i)$.
\end{Remark}

\section{Basic properties of $\beta$-Frobenius extensions}
\label{sec:beta-frobenius-extensions}

In this section, we collect, with proofs, the basic properties of
$\beta$-Frobenius extensions needed below and apply them to $A/B$.
Most of them are known or implicit in the literature.
Lemma~\ref{lem:Z_S(S otimes_T S)} is implicit in the proof of
\cite[Theorem~4.1]{Kadison1999TwistedFrobeniusBimodule}
(see Remark~\ref{rem:comparison-with-Kadison}),
Corollary~\ref{cor:beta-Frobenius to be separale} is
\cite[Corollary~4.1]{Kadison1999TwistedFrobeniusBimodule}, and
Proposition~\ref{prop:beta-Frobenius to be beta'-Frobenius} is
\cite[Proposition~2]{NakayamaTsuzuku1960FrobeniusExtensionsI}
(see also \cite[Proposition~7.3]{Kadison1999FrobeniusExtensions}),
supplemented by an explicit coordinate system.
Proposition~\ref{prop:beta-Frobenius to be H-separable} is a direct
consequence of Sugano's criterion
\cite[Proposition~1]{Sugano1970SeparableFrobenius} and
Lemma~\ref{lem:Z_S(S otimes_T S)}.
For $\beta=1_T$, Corollary~\ref{cor:beta-Frobenius to be separale} and
the characterization of Hirata separability by
condition~\eqref{item:beta-Frobenius to be H-separable forall s} of
Proposition~\ref{prop:beta-Frobenius to be H-separable} are special
cases of \cite[Proposition~2.4]{Miyashita1970Galois}, which Miyashita
cites in connection with his Hirata separability criterion
\cite[p.~317 and Theorem~1.9]{Miyashita1979SkewPolynomialRing}.
For $A/B$,
condition~\eqref{item:beta-Frobenius to be H-separable forall s} is the
original formulation of
\cite[Theorem~1.9]{Miyashita1979SkewPolynomialRing}
(see Remark~\ref{rem:three-forms}).
We include the proofs because they are short and keep the paper
self-contained.

Recall that, for a ring extension $S/T$ and an automorphism $\beta: T \to T$,
$Z_T^\beta(S)=\{s\in S \, | \, \beta(t)s=st \ (\forall \,  t \in T)\}$
and $Z_S(S\otimes_T S)=\{\mu \in S\otimes_T S \, | \,
s\mu = \mu s \ (\forall \, s\in S)\}$.
Suppose that $S/T$ is a $\beta$-Frobenius extension with a
$\beta$-Frobenius coordinate system $(E,z_i,w_i)$.
For each $s' \in S$,
let $E_{s'}$ denote the right $T$-module homomorphism $S \to T$
defined by $s \mapsto E(s's)$ ($s \in S$).
In the proof of the implication \textup{(c)} $\Rightarrow$ \textup{(a)} in
\cite[Proposition~1.3]{FischmanMontgomerySchneider1997FrobeniusExtensions},
the authors construct the $T$-$S$-bimodule isomorphism
\begin{equation}\label{isomorphism from FMS}
    \Phi \colon S \xrightarrow{ \cong }
    {}_\beta\Hom_T(S_T,T_T),
  \quad s \mapsto E_s.
\end{equation}
The inverse $\Phi^{-1}$ is given by
$\eta \mapsto \sum_i \beta^{-1}(\eta(z_i))w_i$.
The following lemma describes $Z_S(S\otimes_T S)$ in terms of
$Z_T^\beta(S)$.

\begin{Lemma}\label{lem:Z_S(S otimes_T S)}
Let $S/T$ be a $\beta$-Frobenius extension with a
$\beta$-Frobenius coordinate system $(E,z_i,w_i)$,
where $\beta$ is an automorphism of $T$. 
The assignment 
\[\sum_i s_i \otimes s_i' \mapsto \sum_i s_i \beta^{-1}(E(s_i'))
\quad (s_i,s_i' \in S)
\]
defines a left $S$-module homomorphism 
$\Omega:S \otimes_T S \to S$, which induces an isomorphism of additive groups
\[
\hat{\Omega}=\Omega|_{Z_S(S \otimes_T S)}
: Z_S(S\otimes_T S) \xrightarrow{\cong} Z_T^\beta(S).
\]
Its inverse $\hat{\Omega}^{-1}$ is given by
$u \mapsto \sum_i z_i u \otimes w_i $ 
$(u \in Z_T^\beta(S))$.
In particular, every element of $Z_S(S \otimes_T S)$ can be written in the form
$\sum_i z_i u \otimes w_i$ for a unique $u \in Z_T^\beta(S)$.
\end{Lemma}

\begin{proof}
Let $S_\beta$ denote $S$ regarded as a right $T$-module
with action $s \cdot t = s \beta(t)$ ($s \in S$, $t \in T$).
Thus every $\theta \in \Hom_T(S_\beta,S_T)$ satisfies
$\theta(s t) =\theta(s)\beta^{-1}(t)$ for all $s \in S$ and $t \in T$. 
Since $s=\sum_i z_i  E(w_i s)=\sum_i z_i E_{w_i}(s)$
for every $s \in S$, the families $(z_i)$ and $(E_{w_i})$
form a finite dual basis for the right $T$-module $S_T$. 
Here $E_{w_i}$ is the right $T$-module homomorphism $S \to T$
defined immediately before this lemma. 
Hence, by \cite[Lemma~2.1]{Kadison1999TwistedFrobeniusBimodule},
we also obtain the isomorphism of $S$-$S$-bimodules
\[
    \Psi \colon S\otimes_T \left({}_\beta \Hom_T(S_T,T_T)\right)
    \xrightarrow{ \cong } \Hom_T(S_\beta,S_T),
    \quad s' \otimes \xi \mapsto
[s \mapsto s'\beta^{-1}(\xi(s))].
\]
The tensor product carries the outer $S$-actions. 
On $\Hom_T(S_\beta,S_T)$, the $S$-actions are given by
$(s_1\cdot\theta\cdot s_2)(s)=s_1\theta(s_2s)$ 
($s,s_1,s_2\in S$).
The inverse $\Psi^{-1}$ is given by
$\theta \mapsto \sum_i \theta(z_i) \otimes E_{w_i}$.
Kadison's lemma shows that $\Psi$ is bijective; that $\Psi$ is well
defined and compatible with the $S$-actions follows directly from the
definitions. For completeness, we verify the formula for $\Psi^{-1}$.
For $\theta\in\Hom_T(S_\beta,S_T)$ and $s\in S$, the relation
$\theta(st)=\theta(s)\beta^{-1}(t)$ gives
\[
\Psi\Bigl(\sum_i\theta(z_i)\otimes E_{w_i}\Bigr)(s)
=\sum_i\theta(z_i)\beta^{-1}(E(w_is))
=\theta\Bigl(\sum_i z_iE(w_is)\Bigr)=\theta(s).
\]
For $s'\in S$ and $\xi\in{}_\beta\Hom_T(S_T,T_T)$, the element
$\sum_i\beta^{-1}(\xi(z_i))\cdot E_{w_i}$ of
${}_\beta\Hom_T(S_T,T_T)$ sends each $s\in S$ to
$\sum_i\xi(z_i)E(w_is)=\xi(s)$; hence
\[
\sum_i\Psi(s'\otimes\xi)(z_i)\otimes E_{w_i}
=\sum_i s'\beta^{-1}(\xi(z_i))\otimes E_{w_i}=s'\otimes\xi.
\]
Thus the composition $\Gamma=\Psi \circ (1_S \otimes \Phi)$
defines an isomorphism of $S$-$S$-bimodules
$\Gamma:S \otimes_T S \to \Hom_T(S_\beta,S_T)$, 
where $\Phi$ is the isomorphism in \eqref{isomorphism from FMS}.
Explicitly,
\[\Gamma(s_1 \otimes s_2)
=\Psi(s_1 \otimes \Phi(s_2))
=[s \mapsto s_1 \beta^{-1}(E_{s_2}(s))] \quad
(s,s_1,s_2 \in S).
\]
Since $\Phi^{-1}(E_s)=\sum_i \beta^{-1}(E(sz_i))w_i=s$ for every $s \in S$,
the inverse $\Gamma^{-1}=(1_S \otimes \Phi^{-1})\circ \Psi^{-1}$
is given by
\begin{align*}
\Gamma^{-1}(\theta)
&=(1_S \otimes \Phi^{-1})(\Psi^{-1}(\theta))\\
&=\sum_i \theta(z_i) \otimes \Phi^{-1}(E_{w_i})\\
&=\sum_i \theta(z_i) \otimes w_i
\end{align*}
for every $\theta \in \Hom_T(S_\beta,S_T)$.
Restricting $\Gamma$ yields an isomorphism of additive groups
\[
\hat{\Gamma}=\Gamma|_{Z_S(S\otimes_TS)}\colon
Z_{S}(S \otimes_T S) \xrightarrow{\cong}
\Hom_{S\text{-}T}({}_SS_\beta, {}_SS_T).
\]
Here, $\Hom_{S\text{-}T}({}_SS_\beta, {}_SS_T)$ denotes the additive group
of $S$-$T$-bimodule homomorphisms from ${}_SS_\beta$ to ${}_SS_T$.
By the formula for the $S$-actions above, an element
$\theta\in\Hom_T(S_\beta,S_T)$ is $S$-central precisely when
$\theta(ss')=s\theta(s')$ for all $s,s'\in S$. This is exactly
the condition for $\theta$ to be left $S$-linear.
Since $\Gamma$ is an $S$-$S$-bimodule isomorphism, it restricts to the
stated isomorphism of additive groups.
Evaluation at $1$ gives an isomorphism of additive groups
\[
  \Delta\colon\Hom_{S\text{-}T}({}_SS_\beta,{}_SS_T)\xrightarrow{\cong} Z_T^\beta(S),
  \quad \theta\mapsto\theta(1),
\]
as in the proof of \cite[Corollary~4.1]{Kadison1999TwistedFrobeniusBimodule}.
Indeed, left $S$-linearity gives $\theta(s)=s\theta(1)$ for all 
$s\in S$ and $\theta \in \Hom_{S\text{-}T}({}_SS_\beta,{}_SS_T)$.
For every $t\in T$, the left $S$-linearity and right $T$-linearity of
$\theta$ give
\[
  \beta(t)\theta(1)=\theta(\beta(t))=\theta(1\cdot t)=\theta(1)t,
\]
where $1\cdot t$ is taken in $S_\beta$. 
Therefore $\Delta(\theta)=\theta(1)\in Z_T^\beta(S)$. 
Conversely, if $u\in Z_T^\beta(S)$,
the map $s\mapsto su$ is left $S$-linear and is right $T$-linear because
$(s\beta(t))u=(su)t$ for all $s\in S$ and $t\in T$.
Thus $\Delta^{-1}(u)=[s\mapsto su]$.
In the notation of \cite[Eq.~(17)]{Kadison1999TwistedFrobeniusBimodule},
$Z_T^\beta(S)=C_S^{\beta^{-1}}(T)$.
Consequently, 
the composition $\Delta \circ \hat{\Gamma}$ gives an isomorphism of additive groups
$Z_S(S\otimes_TS) \cong Z_T^\beta(S)$.
Explicitly, for $\sum_i s_i \otimes s_i' \in Z_S(S \otimes_T S)$ 
($s_i,s_i' \in S$)
and $u \in Z_T^\beta(S)$, we have
\begin{align*}
(\Delta \circ \hat{\Gamma})\left(\sum_i s_i \otimes s_i'\right)
&=\sum_i s_i \beta^{-1}(E(s_i')),\\
(\hat{\Gamma}^{-1} \circ \Delta^{-1})(u)
&=\sum_i z_i u \otimes w_i.
\end{align*}
Finally, the map $\Omega$ in the statement satisfies
\[
    \Omega \left(\sum_i s_i \otimes s'_i \right)
    =\sum_i s_i \beta^{-1}(E(s'_i))
    =\Gamma \left(\sum_i s_i \otimes s'_i \right)(1)
    \quad (s_i,s'_i \in S).
\]
Hence $\Omega$ is a well-defined homomorphism of left $S$-modules, and
its restriction $\hat{\Omega}=\Omega|_{Z_S(S\otimes_T S)}$ 
coincides with $\Delta \circ \hat{\Gamma}$.
Therefore $\hat{\Omega}$ is an isomorphism of additive groups, and its
inverse $\hat{\Omega}^{-1}=\hat{\Gamma}^{-1}\circ\Delta^{-1}$ 
is given by $u\mapsto\sum_i z_i u\otimes w_i$ 
($u \in Z_T^\beta(S)$).
\end{proof}

\begin{Remark}
By Proposition~\ref{prop:rho^{m-1}-FCS},
$(\lambda,y_i,x^i)$ is a $\rho^{m-1}$-Frobenius coordinate system for $A/B$.
Applying Lemma~\ref{lem:Z_S(S otimes_T S)} to this coordinate system gives
\[
Z_A(A \otimes_B A)=\left\{\sum_{i=0}^{m-1} y_i u \otimes x^i \, \bigg| \, 
u \in Z_B^{\rho^{m-1}}(A) \right\}. 
\]
In Miyashita's notation, $f^*=f$ when $I=fR=Rf$. Moreover, the condition
$fr\in I$ imposed on the element $r$ in
\cite[Lemma~1.7]{Miyashita1979SkewPolynomialRing} holds automatically
because $I=fR$. Evaluating the bimodule homomorphisms in that lemma at
$1+I$ gives the displayed formula.
This description recovers the formulas for the automorphism case $D=0$
and the derivation case $\rho=1_B$ in
\cite[Lemmas~2.1 and~3.1]{YamanakaIkehata2012AlternativeProof}, respectively.
It also recovers the formula in \cite[Lemma~2.1]{Yamanaka2017AlternativeProofII}
under the additional assumptions that $\rho D=D\rho$ and that the right
coefficients of $f$ are fixed by $\rho$.
\end{Remark}

\begin{Corollary}[{\cite[Corollary~4.1]{Kadison1999TwistedFrobeniusBimodule}; see also \cite[Proposition~7.5(2)]{Kadison1999FrobeniusExtensions}}]
    \label{cor:beta-Frobenius to be separale}
Let $S/T$ be a $\beta$-Frobenius extension with a
$\beta$-Frobenius coordinate system $(E,z_i,w_i)$,
where $\beta$ is an automorphism of $T$.
Then $S/T$ is separable if and only if there exists
$u \in Z_T^\beta(S)$ such that $\sum_iz_iuw_i=1$.
\end{Corollary}

\begin{proof}
By Lemma~\ref{lem:Z_S(S otimes_T S)}, the elements of $Z_S(S\otimes_T S)$
are precisely the tensors $\sum_i z_i u\otimes w_i$ with $u\in Z_T^\beta(S)$,
and the parameter $u$ is unique. The multiplication map sends this tensor to
$\sum_i z_i u w_i$. By the definition of separability, $S/T$ is separable
if and only if such a tensor maps to $1$.
\end{proof}

\begin{Remark}\label{rem:comparison-with-Kadison}
The isomorphism $\Gamma$ used to establish
Lemma~\ref{lem:Z_S(S otimes_T S)}
is a specialization to $\beta$-Frobenius extensions
of the Hom--tensor correspondence used in the proof of
\cite[Theorem~4.1]{Kadison1999TwistedFrobeniusBimodule}.
The description of $Z_S(S\otimes_T S)$ in
Lemma~\ref{lem:Z_S(S otimes_T S)} is also implicit in that proof.
Corollary~\ref{cor:beta-Frobenius to be separale}
is Kadison's separability criterion
\cite[Corollary~4.1]{Kadison1999TwistedFrobeniusBimodule},
expressed in our notation.
In the present proof, the criterion follows by applying the multiplication
map to the $S$-central tensors described 
in Lemma~\ref{lem:Z_S(S otimes_T S)}.
\end{Remark}

The following lemma establishes the equivalence of the three conditions
in Proposition~\ref{prop:beta-Frobenius to be H-separable}.

\begin{Lemma}
\label{lem:H-separability elements}
Let $S/T$ be a $\beta$-Frobenius extension with a
$\beta$-Frobenius coordinate system $(E,z_i,w_i)$,
where $\beta$ is an automorphism of $T$. 
Fix a finite index set $J$ and families $(v_j)_{j\in J}$ in $Z_T(S)$ and
$(u_j)_{j\in J}$ in $Z_T^\beta(S)$. Then the following conditions are equivalent.
\begin{enumerate}
\item\label{item:H-separability elements forall s} 
For every $s \in S$, $\sum_j v_j s u_j=\beta^{-1}(E(s))$.
\item\label{item:H-separability elements z_i} 
For every $i$, $\sum_j v_j z_i u_j=\beta^{-1}(E(z_i))$.

\item\label{item:H-separability elements w_i} 
For every $i$, $\sum_j v_j w_i u_j=\beta^{-1}(E(w_i))$.
\end{enumerate}
\end{Lemma}

\begin{proof}
The implication $\eqref{item:H-separability elements forall s}  
\Rightarrow \eqref{item:H-separability elements z_i}$ is immediate.

We show that \eqref{item:H-separability elements z_i}
implies \eqref{item:H-separability elements w_i}.
Assume \eqref{item:H-separability elements z_i}.
The relation $tu_j=u_j\beta^{-1}(t)$ holds for all $t\in T$ and $j\in J$.
Using this relation and the right $T$-linearity of $E$, we obtain the
following for every $i$:
\begin{align*}
\sum_j v_j w_i u_j
&=\sum_{j} v_j \left(\sum_k z_k E(w_k w_i)\right) u_j\\
&=\sum_k \left(\sum_j v_j z_k u_j\right) \beta^{-1}(E(w_k w_i))\\
&=\sum_{k}\beta^{-1}(E(z_k)) \beta^{-1}(E(w_k w_i))\\
&=\beta^{-1}\left(E\left(\sum_k z_k E(w_k w_i) \right)\right)\\
&=\beta^{-1}(E(w_i)).
\end{align*}

Finally, we show that \eqref{item:H-separability elements w_i}
implies \eqref{item:H-separability elements forall s}.
Assume \eqref{item:H-separability elements w_i}.
Since each $v_j$ commutes with $T$ and $\beta^{-1}\circ E$ is left $T$-linear,
we obtain the following for every $s\in S$:
\begin{align*}
\sum_j v_j s u_j
&=\sum_{j} v_j \left( \sum_i \beta^{-1}(E(s z_i))w_i \right) u_j\\
&=\sum_{i}\beta^{-1}(E(s z_i)) \left(\sum_j v_j w_i u_j\right)\\
&=\sum_{i}\beta^{-1}(E(s z_i)) \beta^{-1}(E(w_i))\\
&=\beta^{-1}\left(E\left(\sum_i \beta^{-1}(E(s z_i)) w_i \right)\right)\\
&=\beta^{-1}(E(s)).
\end{align*}
\end{proof}

Lemmas~\ref{lem:Z_S(S otimes_T S)} 
and~\ref{lem:H-separability elements}  yield the following criterion for
Hirata separability.

\begin{Proposition}\label{prop:beta-Frobenius to be H-separable}
Let $S/T$ be a $\beta$-Frobenius extension with a
$\beta$-Frobenius coordinate system $(E,z_i,w_i)$,
where $\beta$ is an automorphism of $T$. 
Then $S/T$ is Hirata separable if and only if there exist
finitely many elements $v_j \in Z_T(S)$ and
$u_j \in Z_T^\beta(S)$ satisfying one (and hence all) of
the following equivalent conditions.
\begin{enumerate}
\item\label{item:beta-Frobenius to be H-separable forall s} 
For every $s \in S$, $\sum_j v_j s u_j=\beta^{-1}(E(s))$.
\item\label{item:beta-Frobenius to be H-separable z_i} 
For every $i$, $\sum_j v_j z_i u_j=\beta^{-1}(E(z_i))$.
\item\label{item:beta-Frobenius to be H-separable w_i} 
For every $i$, $\sum_j v_j w_i u_j=\beta^{-1}(E(w_i))$.
\end{enumerate}
\end{Proposition}

\begin{proof}
By Sugano's criterion \cite[Proposition~1]{Sugano1970SeparableFrobenius}
and Lemma~\ref{lem:Z_S(S otimes_T S)},
$S/T$ is Hirata separable if and only if there exist
finitely many elements $v_j \in Z_T(S)$ and $u_j \in Z_T^\beta(S)$ such that
\begin{equation}\label{eq:1 otimes 1}
    1 \otimes 1=\sum_{j} v_j \left( \sum_i z_i u_j \otimes w_i\right)
    =\sum_{i,j}  v_j z_i u_j \otimes w_i.
\end{equation}
Fix a finite index set $J$ and families $(v_j)_{j\in J}$ in $Z_T(S)$ and
$(u_j)_{j\in J}$ in $Z_T^\beta(S)$.
By Lemma~\ref{lem:H-separability elements}, conditions
\eqref{item:beta-Frobenius to be H-separable forall s},
\eqref{item:beta-Frobenius to be H-separable z_i},
and \eqref{item:beta-Frobenius to be H-separable w_i} are equivalent.
It remains to show that \eqref{eq:1 otimes 1} is equivalent to
condition~\eqref{item:beta-Frobenius to be H-separable forall s} for these families.

Suppose that these families satisfy \eqref{eq:1 otimes 1}.
Let $\Omega:S\otimes_T S \to S$ be the left $S$-module homomorphism
from Lemma~\ref{lem:Z_S(S otimes_T S)}, 
and fix $s \in S$. 
Since $E(w_i s)\in T$ and $u_j\in Z_T^\beta(S)$, we have
$E(w_i s)u_j=u_j\beta^{-1}(E(w_i s))$.
It follows that
\begin{align*}
\sum_j v_j s u_j
&=\sum_j v_j \left(\sum_i z_i E(w_i s)\right)u_j\\
&=\sum_{i,j} v_j z_i u_j \beta^{-1}(E(w_i s))\\
&=\Omega\left(\sum_{i,j} v_j z_i u_j \otimes w_i s \right)\\
&=\Omega((1 \otimes 1)s)\\
&=\beta^{-1}(E(s)).
\end{align*}
The fourth equality follows by multiplying both sides of \eqref{eq:1 otimes 1}
on the right by $s$ and applying $\Omega$.

Conversely, suppose that condition~\eqref{item:beta-Frobenius to be H-separable forall s}
holds for these families. Evaluating the identity at each $z_i$, we obtain
\begin{align*}
\sum_{i,j}v_j z_i u_j \otimes w_i
&=\sum_i \beta^{-1}(E(z_i)) \otimes w_i \\
&=1 \otimes \left(\sum_i \beta^{-1}(E(z_i))w_i\right)\\
&=1 \otimes 1.
\end{align*}
The second equality uses the balancing relation in $S\otimes_T S$, since
$\beta^{-1}(E(z_i))\in T$. 
The last equality follows from the identity
$s=\sum_i \beta^{-1}(E(sz_i)) w_i$ with $s=1$.
Thus $v_j$ and $u_j$ satisfy \eqref{eq:1 otimes 1},
so $S/T$ is Hirata separable.
\end{proof}

For a ring extension $S/T$ and an automorphism $\gamma$ of $T$,
Nakayama and Tsuzuku
\cite{NakayamaTsuzuku1960FrobeniusExtensionsI}
denote by $\Hom_{T,\gamma}(S_T,T_T)$ the additive group
of all additive maps $\psi:S\to T$ satisfying
$\psi(st)=\psi(s)\gamma(t)$ $(s\in S,\ t\in T)$.
The $T$-$S$-bimodule structure on this group is given by
\[
(t\cdot\psi\cdot a)(s)=t\psi(as)
\quad (t\in T,\ a,s\in S).
\]
They call $S/T$ a $\gamma$-Frobenius extension if
$S_T$ is finitely generated and projective and
$S\cong\Hom_{T,\gamma}(S_T,T_T)$
as $T$-$S$-bimodules
(see \cite[Definition, p.~91]
{NakayamaTsuzuku1960FrobeniusExtensionsI}).
To relate their convention to ours, note that the map
\[
{}_\beta\Hom_T(S_T,T_T)
\rightarrow
\Hom_{T,\beta^{-1}}(S_T,T_T),
\quad
\eta\mapsto\beta^{-1}\circ\eta,
\]
is an isomorphism of $T$-$S$-bimodules. 
Its inverse is defined by 
$\theta \mapsto \beta \circ \theta$ 
($\theta \in \Hom_{T,\beta^{-1}}(S_T,T_T)$). 
Thus a $\beta$-Frobenius extension in our sense is
a $\beta^{-1}$-Frobenius extension in their sense,
and conversely.
By \cite[Proposition~2]
{NakayamaTsuzuku1960FrobeniusExtensionsI},
for any automorphism $\gamma'$ of $T$,
a $\gamma$-Frobenius extension in their sense is
$\gamma'$-Frobenius if and only if $\gamma'\circ\gamma^{-1}$ is the
restriction to $T$ of an inner automorphism of $S$.
Taking $\gamma=\beta^{-1}$ and $\gamma'=(\beta')^{-1}$ gives
$(\beta')^{-1}\circ\beta$ as the automorphism in this criterion.
In our convention, the criterion is also stated in
\cite[Proposition~7.3]{Kadison1999FrobeniusExtensions}, with the inner
automorphism induced by a unit of $S$, and
\cite[p.~65]{Kadison1999FrobeniusExtensions} gives the corresponding
Frobenius coordinate system when $\beta'=1_T$.
We state the criterion below together with a $\beta'$-Frobenius
coordinate system for arbitrary $\beta'$.

\begin{Proposition}[{\cite[Proposition~2]{NakayamaTsuzuku1960FrobeniusExtensionsI}; see also \cite[Proposition~7.3]{Kadison1999FrobeniusExtensions}}]
    \label{prop:beta-Frobenius to be beta'-Frobenius}
Let $S/T$ be a $\beta$-Frobenius extension with a
$\beta$-Frobenius coordinate system $(E,z_i,w_i)$,
where $\beta$ is an automorphism of $T$. 
For an automorphism $\beta'$ of $T$,  
$S/T$
is $\beta'$-Frobenius if and only if there exists
$u \in S^\times$ such that
\begin{equation}
(\beta')^{-1}(\beta(t))=utu^{-1} \quad (\forall \, t \in T).
\label{eq:condition for beta'-Frobenius}
\end{equation}
For every unit $u$ satisfying
\eqref{eq:condition for beta'-Frobenius},
$(E_{u^{-1}},z_i,uw_i)$ is a
$\beta'$-Frobenius coordinate system for $S/T$,
where $E_{u^{-1}}:S\to T$ is defined by $E_{u^{-1}}(s)=E(u^{-1}s)$.
\end{Proposition}

\begin{proof}
The equivalence follows from
\cite[Proposition~2]{NakayamaTsuzuku1960FrobeniusExtensionsI}
by the discussion preceding the proposition.
We include a proof because it also yields an explicit
$\beta'$-Frobenius coordinate system.

First, suppose that there exists $u \in S^\times$ satisfying 
\eqref{eq:condition for beta'-Frobenius}. 
Recall the $T$-$S$-bimodule isomorphism
$\Phi:S \xrightarrow{\cong} {}_\beta\Hom_T(S_T,T_T)$
defined in \eqref{isomorphism from FMS} at the beginning of this section.
The map $\Phi(u^{-1})=E_{u^{-1}}$ is 
a right $T$-module homomorphism.
By \eqref{eq:condition for beta'-Frobenius}, conjugation by $u$,
$s\mapsto usu^{-1}$, maps $T$ onto $T$ and restricts to the
automorphism $(\beta')^{-1}\circ\beta$ of $T$. Hence conjugation by
$u^{-1}$ restricts to its inverse, that is,
$\beta^{-1}(\beta'(t))=u^{-1}tu$ for every $t\in T$.
Hence, for all $t\in T$ and $s\in S$,
\begin{align*}
E_{u^{-1}}(t s)
&=E(u^{-1}ts)\\
&=E\left(\beta^{-1}(\beta'(t))u^{-1}s\right)\\
&=\beta\left(\beta^{-1}(\beta'(t))\right)E(u^{-1}s)\\
&=\beta'(t)E_{u^{-1}}(s).
\end{align*}
Set $z_i'=z_i$ and $w_i'=uw_i$, 
and fix $s \in S$. 
Then we obtain 
\begin{align*}
\sum_i z_i' E_{u^{-1}}(w_i's)
=\sum_i z_i E(u^{-1}uw_is)
=\sum_i z_i E(w_i s)=s.
\end{align*}
Also, \eqref{eq:condition for beta'-Frobenius} gives 
$(\beta')^{-1}(t)u=u\beta^{-1}(t)$ 
for any $t \in T$, 
and hence
\begin{align*}
\sum_i(\beta')^{-1}(E_{u^{-1}}(s z_i'))w_i'
&=\sum_i (\beta')^{-1}(E(u^{-1}sz_i))uw_i\\
&=u \sum_i \beta^{-1}(E(u^{-1}sz_i))w_i\\
&=uu^{-1}s\\
&=s.
\end{align*}
Thus $(E_{u^{-1}},z_i,uw_i)$ is a
$\beta'$-Frobenius coordinate system for $S/T$.

Conversely, let $(E',z_k',w_k')$ be a $\beta'$-Frobenius coordinate system
for $S/T$.
Since $E'$ is a right $T$-module homomorphism,
the isomorphism $\Phi:S \xrightarrow{\cong} {}_\beta\Hom_T(S_T,T_T)$
defined in \eqref{isomorphism from FMS} 
shows that $E'(s)=E(vs)$ for any $s \in S$, where 
\begin{align*}
v=\Phi^{-1}(E')=\sum_i \beta^{-1}(E'(z_i))w_i \in S. 
\end{align*}
Similarly, since $E$ is a right $T$-module homomorphism, 
the $\beta'$-Frobenius coordinate system $(E',z_k',w_k')$ gives an element
\[
u = \sum_k (\beta')^{-1}(E(z_k'))w_k' \in S
\]
such that $E(s)=E'(u s)$ for every $s \in S$.
We then have
\begin{equation}\label{eq:s_{E'}s}
    v s =\sum_i \beta^{-1}(E(v s z_i) )w_i
    =\sum_i\beta^{-1}(E'(sz_i))w_i \quad (\forall \, s \in S)
\end{equation}
and
\begin{equation}\label{eq:s_{E}s}
    u s
    =\sum_k (\beta')^{-1} (E'(usz'_k))w'_k 
    =\sum_k (\beta')^{-1}(E(sz'_k))w'_k \quad (\forall \, s \in S).
\end{equation}
Setting $s=u$ in \eqref{eq:s_{E'}s} gives 
\[
vu=\sum_i\beta^{-1}(E'(uz_i))w_i
=\sum_i\beta^{-1}(E(z_i))w_i=1.
\]
Similarly, setting $s=v$ in \eqref{eq:s_{E}s} gives 
\[
u v
=\sum_k (\beta')^{-1}(E(vz'_k))w'_k
=\sum_k (\beta')^{-1}(E'(z'_k))w'_k
=1.
\]
Hence $v$ and $u$ are units in $S$ with $u=v^{-1}$.
Furthermore, setting $s=t \in T$ in \eqref{eq:s_{E}s} yields 
\begin{align*}
    ut
    &=\sum_k(\beta')^{-1}(E(tz_k'))w_k'\\
    &=\sum_k (\beta')^{-1}(\beta(t)E(z_k'))w_k'\\
    &=(\beta')^{-1}(\beta(t))\sum_k (\beta')^{-1}(E(z_k'))w_k'\\
    &=(\beta')^{-1}(\beta(t))u.
\end{align*}
Multiplying on the right by $u^{-1}$ gives \eqref{eq:condition for beta'-Frobenius}.
\end{proof}

Proposition~\ref{prop:beta-Frobenius to be beta'-Frobenius} yields the following corollary.

\begin{Corollary}\label{cor:beta-Frobenius to be Frobenius}
Let $S/T$ be a $\beta$-Frobenius extension with a
$\beta$-Frobenius coordinate system $(E,z_i,w_i)$,
where $\beta$ is an automorphism of $T$.   
Then $S/T$ is Frobenius if and only if 
$S^\times \cap Z_T^{\beta}(S) \neq \emptyset$.
For every $u \in S^\times\cap Z_T^{\beta}(S)$,
$(E_{u^{-1}},z_i,uw_i)$ is a Frobenius coordinate system
for $S/T$, where $E_{u^{-1}}:S\to T$ is defined by
$E_{u^{-1}}(s)=E(u^{-1}s)$.
\end{Corollary}

\begin{proof}
Taking $\beta'=1_T$ in Proposition~\ref{prop:beta-Frobenius to be beta'-Frobenius},
we see that $S/T$ is Frobenius if and only if there exists
$u \in S^\times$ such that
\begin{align*}
    \beta(t)=utu^{-1} \quad (\forall \, t \in T).
\end{align*}
For a unit $u$, the displayed identity is equivalent to $u\in Z_T^\beta(S)$.
For every $u\in S^\times\cap Z_T^{\beta}(S)$,
Proposition~\ref{prop:beta-Frobenius to be beta'-Frobenius}
shows that $(E_{u^{-1}},z_i,uw_i)$ is a Frobenius coordinate system for $S/T$.
\end{proof}

\begin{Remark}
For every $u\in S^\times$, we have $u\in Z_T^\beta(S)$ if and only if
$u^{-1}\in Z_T^{\beta^{-1}}(S)$.
Under the hypotheses of Corollary~\ref{cor:beta-Frobenius to be Frobenius},
it follows that $S/T$ is Frobenius if and only if
$S^\times\cap Z_T^{\beta^{-1}}(S)\neq\emptyset$.
The coordinate system $(E_{u^{-1}},z_i,uw_i)$ in
Corollary~\ref{cor:beta-Frobenius to be Frobenius} also appears in
\cite[p.~65]{Kadison1999FrobeniusExtensions}.
\end{Remark}

\section{Alternative proofs of Miyashita's theorems}
\label{sec:miyashita-alternative-proofs}

We give alternative proofs of Theorems~\ref{thm:separable}--\ref{thm:Frobenius}
by applying the criteria of Section~\ref{sec:beta-frobenius-extensions} to the
$\rho^{m-1}$-Frobenius coordinate system $(\lambda,y_i,x^i)$ for $A/B$
constructed in Proposition~\ref{prop:rho^{m-1}-FCS}.

\begin{proof}[Proof of Theorem~\ref{thm:separable}]
By Proposition~\ref{prop:rho^{m-1}-FCS} and
Corollary~\ref{cor:beta-Frobenius to be separale},
$f$ is separable if and only if 
there exists $u \in Z_B^{\rho^{m-1}}(A)$ such that 
$\sum_{i=0}^{m-1}y_i u x^i=1$. 
\end{proof}

\begin{proof}[Proof of Theorem~\ref{thm:H-separable}]
By Proposition~\ref{prop:rho^{m-1}-FCS} and
condition~\eqref{item:beta-Frobenius to be H-separable w_i}
of Proposition~\ref{prop:beta-Frobenius to be H-separable},
$f$ is Hirata separable
if and only if there exist finitely many elements
$v_j \in Z_B(A)$ and $u_j \in Z_B^{\rho^{m-1}}(A)$ such that 
\begin{equation}\label{eq:H-separability for A/B}
\sum_j v_j x^i u_j=\rho^{1-m}(\lambda(x^i)) \quad (0 \leq i \leq m-1).
\end{equation}
By the definition of $\lambda$, we have $\lambda(x^{m-1})=1$ and
$\lambda(x^i)=0$ $(0 \leq i \leq m-2)$.
Since $\rho^{1-m}$ fixes $0$ and $1$, 
\eqref{eq:H-separability for A/B}
is equivalent to the identities
\[
\sum_j v_j x^{m-1} u_j=1 \quad \text{and}
\quad \sum_j v_j x^{i} u_j=0 \quad (0 \leq i \leq m-2).
\qedhere
\]
\end{proof}

\begin{Remark}
The same coordinate system also gives an equivalent criterion 
in terms of the $y_i$: 
$f$ is Hirata separable if and only if there exist finitely
many elements
$v_j \in Z_B(A)$ and $u_j \in Z_B^{\rho^{m-1}}(A)$
such that
\begin{equation}\label{eq:H-separability for A/B with y_i-1}
    \sum_j v_j y_0 u_j=1 \quad \text{and} \quad 
    \sum_j v_j y_i u_j =0 \quad (1 \leq i \leq m-1).
\end{equation}
Indeed, by Proposition~\ref{prop:rho^{m-1}-FCS} and
condition~\eqref{item:beta-Frobenius to be H-separable z_i}
of Proposition~\ref{prop:beta-Frobenius to be H-separable},
$f$ is Hirata separable if and only if there exist finitely many elements
$v_j \in Z_B(A)$ and $u_j \in Z_B^{\rho^{m-1}}(A)$ such that
\begin{equation}\label{eq:H-separability for A/B with y_i-2}
\sum_j v_j y_i u_j =\rho^{1-m}(\lambda(y_i)) 
\quad (0 \leq i \leq m-1).
\end{equation}
By the definitions of $\lambda$ and $y_i$, we have
$\lambda(y_0)=1$ and
$\lambda(y_i)=0$ $(1 \leq i \leq m-1)$.
Since $\rho^{1-m}$ fixes $0$ and $1$,
\eqref{eq:H-separability for A/B with y_i-2} is equivalent to
\eqref{eq:H-separability for A/B with y_i-1} for any such families
$(v_j)$ and $(u_j)$.
The identities in \eqref{eq:H-separability for A/B with y_i-1} also appear
in the earlier proofs for $B[X;\rho]$
\cite[pp.~1016--1017]{YamanakaIkehata2012AlternativeProof}
and, under the additional assumptions mentioned in
Section~\ref{sec:introduction}, for $B[X;\rho,D]$
\cite[proof of Proposition~1.4]{Yamanaka2017AlternativeProofII}.
\end{Remark}

\begin{Remark}\label{rem:three-forms}
For the coordinate system $(\lambda,y_i,x^i)$, the three conditions of
Proposition~\ref{prop:beta-Frobenius to be H-separable} are the three
forms of the Hirata separability condition found in the literature.
By Remark~\ref{rem:twisted-Frobenius-in-Miyashita}, we have
$\rho^{1-m}(\lambda(p+I))=\kappa^*(p+M_1)$ for every $p\in R$. Hence
condition~\eqref{item:beta-Frobenius to be H-separable forall s} reads
\[
\sum_j v_j(p+I)u_j=\kappa^*(p+M_1) \quad (\forall \, p\in R).
\]
Since the canonical projection $\pi\colon R\to A$ restricts to an
isomorphism of $B$-$B$-bimodules from $R_{m-1}$ to $A$, this is
Miyashita's original formulation
\cite[Theorem~1.9]{Miyashita1979SkewPolynomialRing}, in which the
elements corresponding to $v_j$ and $u_j$ are taken in $R_{m-1}$.
As shown in the proof of Theorem~\ref{thm:H-separable},
condition~\eqref{item:beta-Frobenius to be H-separable w_i} amounts to
the identities in Theorem~\ref{thm:H-separable}, which is Ikehata's
formulation \cite[Theorem~1.1]{Ikehata1981Azumaya}.
By the preceding remark,
condition~\eqref{item:beta-Frobenius to be H-separable z_i} amounts to
\eqref{eq:H-separability for A/B with y_i-1}, the form used in
\cite{Yamanaka2017AlternativeProofII,YamanakaIkehata2012AlternativeProof}.
Lemma~\ref{lem:H-separability elements} shows that these conditions
are equivalent for any given families $(v_j)$ and $(u_j)$.
Moreover, the argument relating \eqref{eq:1 otimes 1} to
condition~\eqref{item:beta-Frobenius to be H-separable forall s} in the
proof of Proposition~\ref{prop:beta-Frobenius to be H-separable} is
essentially Miyashita's proof of
\cite[Theorem~1.9]{Miyashita1979SkewPolynomialRing}, written for an
arbitrary $\beta$-Frobenius coordinate system.
\end{Remark}

\begin{proof}[Proof of Theorem~\ref{thm:Frobenius}]
By Proposition~\ref{prop:rho^{m-1}-FCS} and 
Corollary~\ref{cor:beta-Frobenius to be Frobenius}, 
$f$ is Frobenius
if and only if $A^\times \cap Z_B^{\rho^{m-1}}(A) \neq \emptyset$. 
\end{proof}

\begin{Remark}
By Corollary~\ref{cor:beta-Frobenius to be Frobenius},
for every $u\in A^\times\cap Z_B^{\rho^{m-1}}(A)$,
$(\lambda_{u^{-1}},y_i,ux^i)$ is a Frobenius
coordinate system for $A/B$, where
$\lambda_{u^{-1}}:A\to B$ is defined by
$\lambda_{u^{-1}}(a)=\lambda(u^{-1}a)$.
Miyashita's proof of 
\cite[Proposition~1.13]{Miyashita1979SkewPolynomialRing}
also starts from the isomorphism recalled in
Remark~\ref{rem:twisted-Frobenius-in-Miyashita}.
It reduces the Frobenius property of 
$A/B$ to the condition that
$\rho^{m-1}$ extends to an inner automorphism of $A$; 
the last step of this
reduction is quoted there as well known
\cite[pp.~323--324]{Miyashita1979SkewPolynomialRing}.
The reduction itself is a special case of
\cite[Proposition~2]{NakayamaTsuzuku1960FrobeniusExtensionsI}
(see also \cite[Proposition~7.3]{Kadison1999FrobeniusExtensions}).
Corollary~\ref{cor:beta-Frobenius to be Frobenius} records it, with a
proof, in the form used here, and the Frobenius coordinate system above
is the one given in \cite[p.~65]{Kadison1999FrobeniusExtensions},
specialized to $A/B$.
\end{Remark}

\begin{Example}\label{ex:twist-needed}
Miyashita noted that $R/fR$ need not be Frobenius over $B$
\cite[pp.~317 and~324]{Miyashita1979SkewPolynomialRing}.
The following explicit example shows that the twist $\rho^{m-1}$ in
Proposition~\ref{prop:rho^{m-1}-FCS} cannot be removed in general.
Let $B$ be a field, let $D=0$, let $m\geq 2$, and
let $f=X^m$. Since $D=0$, we have $bX^m=X^m\rho^m(b)$ for every $b\in B$
and $XX^m=X^mX$, so $fR=Rf$ and $f\in R_{(0)}$.
By Proposition~\ref{prop:rho^{m-1}-FCS}, $A/B$ is a
$\rho^{m-1}$-Frobenius extension. We show that $A/B$ is Frobenius if and
only if $\rho^{m-1}=1_B$. If $\rho^{m-1}=1_B$, then
$1\in A^\times\cap Z_B^{\rho^{m-1}}(A)$. Conversely, suppose that
$\rho^{m-1}(b_0)\neq b_0$ for some $b_0\in B$, and let
$u=\sum_{i=0}^{m-1}c_ix^i\in Z_B^{\rho^{m-1}}(A)$ with $c_i\in B$.
Since $xb=\rho^{-1}(b)x$ for every $b\in B$, comparing the coefficients
of $x^0$ in $\rho^{m-1}(b_0)u=ub_0$ gives $\rho^{m-1}(b_0)c_0=c_0b_0$,
and hence $c_0=0$ because $B$ is a field. Since $bx=x\rho(b)$ for every
$b\in B$, we have $Ax=xA$, and therefore $u\in xA$ satisfies
$u^m\in x^mA=\{0\}$. Thus $u$ is not a unit of $A$, and
$A^\times\cap Z_B^{\rho^{m-1}}(A)=\emptyset$. By
Theorem~\ref{thm:Frobenius}, $A/B$ is not Frobenius. For instance, if
$B$ is the field of complex numbers, $\rho$ is complex conjugation, and
$m=2$, then $A/B$ is a $\rho$-Frobenius extension but not a Frobenius
extension.
\end{Example}

\begin{Remark}
Ikehata \cite[Section~6]{Ikehata1980SeparableFrobenius} gave sufficient
conditions under which separable polynomials are Frobenius, in
connection with a question posed by Miyashita
\cite[pp.~317 and~324]{Miyashita1979SkewPolynomialRing}.
A natural next step is to identify, in terms of the coefficients of $f$,
conditions that ensure the existence of a unit in
$Z_B^{\rho^{m-1}}(A)$ beyond these cases.
\end{Remark}

\subsection*{Use of Generative AI}
The author used OpenAI's Codex and Anthropic's Claude for English
translation, language editing, \LaTeX{} formatting, and checking
bibliographic data.
Claude was also used to check the mathematical arguments, to verify the citations against the cited sources, and to draft wording for parts of the text, including some supplementary steps in proofs.
The approach of the paper and its main arguments are the author's own.
The author verified every statement, proof, and citation and takes full
responsibility for the content, accuracy, and integrity of the
manuscript.


\end{document}